\documentclass[11pt,oneside,a4paper,reqno]{amsart}
\usepackage[a4paper,top=2.5cm,bottom=2.5cm,left=2.25cm,right=2.25cm]{geometry}
\usepackage{amssymb,microtype,booktabs,xcolor}
\usepackage[colorlinks=true,linkcolor=blue!45!black,citecolor=blue!45!black,urlcolor=blue!45!black]{hyperref}

\newtheorem{theorem}{Theorem}[section]
\newtheorem{lemma}[theorem]{Lemma}
\newtheorem{proposition}[theorem]{Proposition}
\newtheorem{corollary}[theorem]{Corollary}
\newtheorem{conjecture}[theorem]{Conjecture}
\theoremstyle{definition}
\newtheorem{example}[theorem]{Example}
\newtheorem{definition}[theorem]{Definition}
\newcommand{\R}{\mathbb R}
\newcommand{\ip}[2]{\langle #1,#2\rangle}

\title{Constant distance potentials, cross-polytopes and tight spherical 5-designs}
\author{Tirasan Khandhawit}
\address{Department of Mathematics, Faculty of Science, Mahidol University, Bangkok, Thailand}
\email{\href{mailto:tirasan.kha@mahidol.ac.th}{tirasan.kha@mahidol.ac.th}}
\hypersetup{pdftitle={Constant distance potentials, cross-polytopes and tight spherical 5-designs},
pdfauthor={Tirasan Khandhawit},pdfkeywords={Powered distances, cross-polytopes, icosahedron, tight spherical designs, exact polynomial positivity}}

\begin{document}
\begin{abstract}
We study sums of powered distances from a variable point on a sphere to a collection of fixed points. The fixed points may lie at arbitrary distances from the center, with at least one away from it. We expand the distance powers in spherical harmonics and pair the resulting identities to isolate a radial correction. In dimension $d\ge2$, an analytic argument shows that a constant sixth-power sum requires at least $2d$ points away from the center. With exactly $2d$ points in all, constancy characterizes the regular cross-polytope on a sphere concentric with the given sphere. An analytic argument also characterizes the regular icosahedron in the same way for the tenth-power sum with twelve points in dimension three. For the tenth power in any dimension $d\ge2$, the proof reduces to finitely many univariate angular inequalities, verified by exact computation. The resulting lower bound is $d(d+1)$ points away from the center. With exactly $d(d+1)$ points in all, constancy characterizes tight spherical $5$-designs on spheres concentric with the given sphere.
\end{abstract}
\maketitle
\pagestyle{plain}
\thispagestyle{plain}

\section*{Introduction}

Let $a_1,\ldots,a_N\in\R^d$ and suppose that the sum
\[
 U_p(x)=\sum_{i=1}^N |x-a_i|^{2p}
\]
is constant on a sphere of positive radius. We assume that at least one $a_i$ differs from its center. If $N=2d$ and $p=3$, the points are the vertices of a regular cross-polytope. In dimension three, if $N=12$ and $p=5$, they are the vertices of a regular icosahedron. In each case the polytope and the given sphere have the same center. Conversely, these configurations give a constant sum on every concentric sphere.

Nikolov and Rafailov studied constancy for polygons and regular polytopes \cite{NR11,NR13}. Their cross-polytope conjecture \cite[Conjecture~3]{NR13} asks whether simultaneous constancy at exponents two, four and six for $2d$ distinct points forces a regular cross-polytope. Theorem~\ref{thm:cross} uses only the sixth power and also identifies the center. Nikolov and Rafailov also studied constancy for the vertices of a regular icosahedron \cite[Section~5]{NR13}. Theorem~\ref{thm:ico} characterizes the icosahedron by constancy at exponent ten. Classical spherical design characterizations begin with points on a common sphere. Here the harmonic equations carry different radial weights in different degrees, and we show that at the extremal cardinalities constancy forces a common radius about the center of the given sphere.

In dimension $d\ge2$, constancy of the sixth-power sum requires at least $2d$ points away from the center, counted with multiplicity. For the tenth-power sum the corresponding bound is $d(d+1)$. Among configurations with exactly $d(d+1)$ points in all, constancy characterizes tight spherical $5$-designs on spheres concentric with the given sphere.

Shmalo \cite[Theorem~3]{ShmaloPoly} proves a weighted cross-polytope characterization. For $2d$ points with positive weights, at least one away from the center, simultaneous constancy of the weighted second-, fourth- and sixth-power sums on a sphere forces a concentric regular cross-polytope with all weights equal. Our result strengthens its equal-weight specialization. With positive weights, a constant sixth-power sum can already occur at unequal radii for $2d$ points (Example~\ref{ex:axial}).

The distance expansion gives a system of harmonic equations. We combine them using a polynomial chosen from the inner products of the target configuration. At equal radii this is the annihilator test of Delsarte, Goethals and Seidel \cite{DGS}. To handle unequal radii we pair two tests with reciprocal ratios of radial coefficients, as in the planar Fej\'er argument \cite{Planar}. Elementary radial comparisons suffice for the sixth power. For the tenth power in dimension three, normalized logarithmic slopes give a convex combination of angular polynomials. In arbitrary dimension, an additional comparison between the slopes constrains the weights of this combination. This leaves finitely many univariate angular inequalities to verify by exact computation.

\section{Harmonic equations and the paired identity}\label{sec:harmonic}

\subsection{Generalized Legendre polynomials}
Our starting point is to extend the strategy developed in \cite{Planar} to higher dimensions. Just as functions on a circle can be studied through their Fourier expansions, functions on a sphere can be studied through their spherical harmonic expansions. In our setting, the role of the cosine modes is played by generalized Legendre polynomials.

Fix a unit vector $\xi$ in $\R^d$ and let $x$ vary on the unit sphere. Then $u=\ip{x}{\xi}$ is the cosine of the angle between the two vectors, the counterpart of $\cos(\theta-\varphi)$ in the planar distance formula. A spherical harmonic of degree $\ell$ is the restriction to the sphere of a homogeneous harmonic polynomial of degree $\ell$. If the harmonic is invariant under orthogonal transformations fixing $\xi$, it is called zonal about $\xi$. Its value depends only on $u$ and is polynomial in $u$. Indeed, the invariance allows the homogeneous polynomial to depend on the component perpendicular to $\xi$ only through its squared length, which on the sphere is $1-u^2$. Efthimiou and Frye \cite[Section~4.3, Theorem~4.10]{FE} use the normalization $P_\ell(1)=1$. We rescale to the monic polynomial $H_\ell(u)$, with leading coefficient one. In the plane the invariance includes reflection about the line through $\xi$, selecting the cosine mode.

Equivalently, $H_\ell$ is obtained from $u^\ell$ by subtracting its orthogonal projection onto polynomials of degree at most $\ell-1$, with respect to the distribution of $\ip{x}{\xi}$ under normalized surface measure. In harmonic terms, $H_\ell(\ip{x}{\xi})$ is the restriction of the degree-$\ell$ harmonic component of the homogeneous polynomial $x\mapsto\ip{x}{\xi}^\ell$. The remaining components restrict to polynomials in $u$ of lower degree and are orthogonal to it.

For $d\ge3$, the polynomials $H_\ell$ are the monic Gegenbauer (ultraspherical) polynomials with parameter $(d-2)/2$. In $d=2$ they are the monic Chebyshev polynomials of the first kind, obtained by taking the limit of the monic Gegenbauer normalization as the parameter tends to zero \cite[Eq.~18.7.25]{DLMF}. The explicit Gegenbauer formula and this limit give \cite[Eq.~18.5.10]{DLMF}
\[
\begin{aligned}
 H_0(u)&=1, & H_1(u)&=u,\\
 H_2(u)&=u^2-\frac1d, &
 H_3(u)&=u^3-\frac{3u}{d+2},\\
 H_4(u)&=u^4-\frac{6u^2}{d+4}+\frac{3}{(d+2)(d+4)}, &
 H_5(u)&=u^5-\frac{10u^3}{d+6}+\frac{15u}{(d+4)(d+6)}.
\end{aligned}
\]

\subsection{Expanding the distance powers}
By translation and scaling we may take the testing sphere to be the unit sphere centered at the origin. These operations preserve constancy of the sum. For $r>0$,
\[
 |x-r\xi|^{2p}=(2r)^p(\tau(r)-u)^p,\qquad
 \tau(r)=\frac{r+r^{-1}}{2}=\cosh(\log r).
\]
To see how the radial coefficients arise, take $p=3$ and write $\tau=\tau(r)$. The binomial expansion is $\tau^3-3\tau^2u+3\tau u^2-u^3$. Replacing $u^2$ by $H_2(u)+1/d$ and $u^3$ by $H_3(u)+3u/(d+2)$ gives
\begin{equation}\label{eq:G3}
 (\tau-u)^3=
 \left(\tau^3+\frac{3\tau}{d}\right)H_0(u)
 -3\left(\tau^2+\frac{1}{d+2}\right)H_1(u)
 +3\tau H_2(u)-H_3(u).
\end{equation}
In general we write
\begin{equation}\label{eq:Gexp}
 (\tau-u)^p=\sum_{\ell=0}^p(-1)^\ell\binom p\ell G_\ell(\tau)H_\ell(u).
\end{equation}
The leading term of $G_\ell$ is $\tau^{p-\ell}$. It comes from the binomial term in $u^\ell$, since the coefficient of $H_\ell$ in $u^\ell$ is one. For $p=3$ the polynomials are given by \eqref{eq:G3}, and for $p=5$ the nonconstant harmonic terms are given in \eqref{eq:Gs}. In both cases $G_\ell(\tau)>0$ for $\tau\ge1$ and $1\le\ell\le p$.

Let $a_i=r_i\xi_i$ with $r_i=|a_i|$. After removing the common factor $2^p$ and the fixed multiplier $(-1)^\ell\binom p\ell$, the weight in degree $\ell$ is
\[
 f_\ell(r)=r^p G_\ell(\tau(r)).
\]
For $\ell\ge1$, $f_\ell(r)$ is of order $r^\ell$ as $r\downarrow0$, since $\tau(r)\sim1/(2r)$ and $G_\ell$ is monic of degree $p-\ell$. A point at the origin contributes only a constant, so we set $f_\ell(0)=0$ for $\ell\ge1$ and may give that point any unit direction.

As for a finite Fourier expansion, orthogonality of the different harmonic degrees implies that the distance sum is constant exactly when each nonconstant component vanishes:
\begin{equation}\tag{\ensuremath{*}}\label{eq:components}
 \sum_i f_\ell(r_i)H_\ell(\ip{x}{\xi_i})=0
 \qquad (|x|=1,\ 1\le\ell\le p).
\end{equation}
The addition formula \cite[Theorem~4.11]{FE} converts these identities into moment equations. For a real orthonormal basis $(Y_{\ell m})_m$ of the degree-$\ell$ spherical harmonics, $H_\ell(\ip{x}{\xi})$ is a positive multiple of $\sum_m Y_{\ell m}(x)Y_{\ell m}(\xi)$. Reading the coefficients of $Y_{\ell m}(x)$ in \eqref{eq:components} gives the equivalent conditions
\begin{equation}\label{eq:modes}
 \sum_i f_\ell(r_i)Y(\xi_i)=0
 \qquad\text{for every spherical harmonic $Y$ of degree $1\le\ell\le p$.}
\end{equation}
If all radii are equal and positive, the common weight cancels in each degree. For distinct directions, the resulting equations are the spherical $p$-design condition, since every polynomial of degree at most $p$ restricts to a sum of spherical harmonics of degrees at most $p$.

\subsection{Angular polynomials and paired contributions}

\begin{definition}
An \emph{angular polynomial} is a polynomial of the form
\[
 K(u)=1+\sum_{\ell=1}^p b_\ell H_\ell(u)
\]
that is nonnegative on $[-1,1]$.
\end{definition}

The coefficients $b_\ell$ combine the harmonic equations, just as the Fej\'er coefficients combine the Fourier equations in \cite{Planar}. If all radii are equal and positive, cancel the common weight in each equation of \eqref{eq:components} and evaluate at $\xi_j$. Combining the resulting equations with coefficients $b_\ell$ gives $\sum_i K(\ip{\xi_i}{\xi_j})=N$. The diagonal term is $K(1)$, so $N\ge K(1)$, with all off-diagonal terms zero at equality. This is the classical polynomial argument for the Fisher bound \cite[Theorem~5.10]{DGS}.

The same row sum can be obtained with unequal radii by changing the test. For $s>0$ define
\[
 K(r,s,u)=1+\sum_{\ell=1}^p b_\ell\frac{f_\ell(r)}{f_\ell(s)}H_\ell(u).
\]
In fact, at a point with $r_j>0$ we can evaluate \eqref{eq:components} at $\xi_j$ and divide the degree-$\ell$ equation by $f_\ell(r_j)$. Writing $u_{ij}=\ip{\xi_i}{\xi_j}$ and subtracting the diagonal term gives
\[
 \sum_{i\ne j}K(r_i,r_j,u_{ij})=N-K(1).
\]
The ratio $f_\ell(r)/f_\ell(s)$ contains the radial factor $r^p/s^p$. Multiplying the row at radius $s$ by $s^{2p}$ leaves the symmetric factor $(rs)^p$ in each degree:
\[
 s^{2p}\frac{f_\ell(r)}{f_\ell(s)}
 =(rs)^p\frac{G_\ell(\tau(r))}{G_\ell(\tau(s))}.
\]
The term from the row at radius $r$ has the same factor $(rs)^p$ and the inverse ratio. Summing the weighted rows and grouping the terms for $(i,j)$ and $(j,i)$ gives
\begin{equation}\label{eq:global}
 \sum_{i<j}W_p(r_i,r_j,u_{ij})=(N-K(1))\sum_j r_j^{2p},
 \qquad W_p(r,s,u)=s^{2p}K(r,s,u)+r^{2p}K(s,r,u).
\end{equation}
The weighted row at $s=0$ extends by zero since $s^{2p}/f_\ell(s)=O(s^{2p-\ell})$. The opposite row uses $K(0,r,u)=1$ for $r>0$, giving $W_p(0,r,u)=W_p(r,0,u)=r^{2p}$. As both radii tend to zero, the constant terms tend to zero and the degree-$\ell$ terms are $O(r^\ell s^{2p-\ell}+s^\ell r^{2p-\ell})$. Thus the continuous extension at $(0,0)$ is $W_p(0,0,u)=0$.

For positive radii, set
\[
 A=\tau\!\left(\frac{r^p}{s^p}\right),\qquad
 B_\ell=\tau\!\left(\frac{G_\ell(\tau(r))}{G_\ell(\tau(s))}\right).
\]
Taking the average of each ratio and its inverse gives the first equality below. Since $G_p=1$, we have $B_p=1$. Subtracting $K(u)$ and factoring out $A-1$ gives the second equality for unequal radii:
\begin{equation}\label{eq:pair}
\begin{aligned}
 \frac{W_p(r,s,u)}{2(rs)^p}
 &= A+\sum_{\ell=1}^p b_\ell B_\ell H_\ell(u)\\
 &= K(u)+(A-1)M_p(r,s,u),
\end{aligned}
\end{equation}
where
\begin{equation}\label{eq:res}
 M_p(r,s,u)=1+\sum_{\ell=1}^{p-1}b_\ell\frac{B_\ell-1}{A-1}H_\ell(u).
\end{equation}
At equal positive radii the first line gives $W_p(r,r,u)=2r^{2p}K(u)$. For unequal reciprocal radii ($r\ne s$ and $rs=1$), we have $\tau(r)=\tau(s)$, so all $B_\ell=1$ and $M_p=1$. For quantitative bounds we will use $2(rs)^p(A-1)=(r^p-s^p)^2$.

\begin{proposition}[Cardinality bound]\label{prop:paired}
Suppose the distance sum is constant on the unit sphere and at least one of $a_1,\ldots,a_N$ is nonzero. If every paired contribution for the chosen angular polynomial $K$ is nonnegative, then at least $K(1)$ points are nonzero, counted with multiplicity. In particular $N\ge K(1)$.
\end{proposition}

\begin{proof}
The sum of $r_j^{2p}$ in \eqref{eq:global} is positive, so $N\ge K(1)$. Deleting points at the origin preserves constancy and the paired contributions among the remaining points. Applying the same argument to that list gives the bound on the number of nonzero points.
\end{proof}

\begin{corollary}[Equality at the cardinality bound]\label{cor:paired}
Under the hypotheses of Proposition~\ref{prop:paired}, suppose also that every pair with unequal radii contributes strictly positively. If $N=K(1)$, all radii are equal and positive, and $K(u_{ij})=0$ for $i\ne j$. In particular the points are distinct. If there are exactly $K(1)$ nonzero points, the same conclusions hold for those points after deleting the points at the origin.
\end{corollary}

\begin{proof}
At equality every paired contribution vanishes by \eqref{eq:global}. Strictness for unequal radii forces a common radius, which is positive by hypothesis. Now $W_p(r,r,u)=2r^{2p}K(u)$ gives the angular zeros. The diagonal value $K(1)=N>0$ excludes repeated points. For equality in the number of nonzero points, apply the argument to the list remaining after deletion.
\end{proof}

\section{Cross-polytope rigidity}\label{sec:cross}

The inner products between distinct unit vertices of a regular cross-polytope are $-1$ and $0$. The construction of Delsarte, Goethals and Seidel \cite[Theorem~5.12]{DGS} suggests choosing an angular polynomial of degree three with these zeros. A nonnegative polynomial needs an even multiplicity at the interior zero $0$, while $-1$ contributes a factor $1+u$. Thus $u^2(1+u)$ is the required polynomial up to scale. The constant harmonic coefficient of $u^2$ is $1/d$, and $u^3$ is odd. Hence the normalized polynomial is
\begin{equation}\label{eq:K3}
 K(u)=du^2(1+u)=1+\frac{3d}{d+2}H_1(u)+dH_2(u)+dH_3(u),
 \qquad K(1)=2d.
\end{equation}
Substituting into \eqref{eq:pair}, using $B_3=1$ and collecting the coefficients of $u$, gives
\begin{equation}\label{eq:cubic}
 \frac{W_3(r,s,u)}{2d(rs)^3}
 =\frac{A-B_2}{d}+\frac{3(B_1-1)}{d+2}u+B_2u^2+u^3.
\end{equation}
To prove positivity of this cubic, we compare the ratios from the radial polynomials in \eqref{eq:G3}:
\[
 G_1(t)=t^2+\frac{1}{d+2},\qquad G_2(t)=t,\qquad G_3(t)=1.
\]

\begin{lemma}\label{lem:tau-ratio}
If $r>s>0$, then $s/r<\tau(r)/\tau(s)<r/s$. Equivalently, for any unequal positive radii,
\[
 \left|\log\frac{\tau(r)}{\tau(s)}\right|<\left|\log\frac rs\right|.
\]
\end{lemma}

\begin{proof}
The ratio
\[
 \frac{\tau(r)}{\tau(s)}=\frac{s(r/s)+s^{-1}(s/r)}{s+s^{-1}}
\]
is a weighted average of the two endpoints with positive weights. Taking logarithms, and exchanging $r$ and $s$ if necessary, gives the second form.
\end{proof}

\begin{lemma}\label{lem:sixth-ratios}
For $p=3$ and unequal positive radii,
\[
 A>4B_2^3-3B_2,\qquad B_1\le2B_2^2-1.
\]
\end{lemma}

\begin{proof}
By symmetry, take $r>s$ for the first inequality. By Lemma~\ref{lem:tau-ratio}, both $\tau(r)/\tau(s)$ and its inverse are strictly below $r/s$. Since $\tau(t)=\tau(1/t)$ and $\tau$ is strictly increasing on $[1,\infty)$, we have
\[
 A=\tau\!\left((r/s)^3\right)>
 \tau\!\left((\tau(r)/\tau(s))^3\right)=4B_2^3-3B_2.
\]
The last equality is the identity $\tau(t^3)=4\tau(t)^3-3\tau(t)$, which follows by expanding the definition of $\tau$.

For the second inequality, symmetry allows us to arrange $\tau(r)\ge\tau(s)$. Adding the same positive constant to the numerator and denominator of $\tau(r)^2/\tau(s)^2$ can only bring the ratio closer to one. Thus
\[
 1\le\frac{G_1(\tau(r))}{G_1(\tau(s))}
 \le\left(\frac{\tau(r)}{\tau(s)}\right)^2 .
\]
By monotonicity and $\tau(t^2)=2\tau(t)^2-1$, this gives $B_1\le2B_2^2-1$.
\end{proof}

\begin{proposition}\label{prop:cross-positive}
For the angular polynomial \eqref{eq:K3}, $W_3(r,s,u)\ge0$ for $r,s\ge0$ and $u\in[-1,1]$, with strict inequality whenever $r\ne s$.
\end{proposition}

\begin{proof}
The formulas in Section~\ref{sec:harmonic} give nonnegativity at equal radii and strict positivity when exactly one radius is zero. For unequal positive radii we show that \eqref{eq:cubic} is positive. For $u\ge0$ this follows from $A>B_2$ and nonnegativity of the remaining terms. For $-1\le u\le0$, the bounds of Lemma~\ref{lem:sixth-ratios} give the strict lower bound
\[
 u^2(1+u)+(B_2-1)
   \left(u^2+\frac{6(B_2+1)}{d+2}u+\frac{4B_2(B_2+1)}{d}\right).
\]
The first term is the angular polynomial divided by $d$. Completing the square in the quadratic in parentheses gives
\[
 \left(u+\frac{3(B_2+1)}{d+2}\right)^2
 +(B_2+1)\left(\frac{4B_2}{d}-\frac{9(B_2+1)}{(d+2)^2}\right).
\]
Since $B_2\ge1$, the last bracket is at least $B_2(4d^2-2d+16)/(d(d+2)^2)>0$. Thus the lower bound for the cubic is nonnegative. The comparison for $A$ is strict, including for unequal reciprocal radii, when $B_2=1$.
\end{proof}

\begin{theorem}\label{thm:cross}
Let $d\ge2$ and let $a_1,\ldots,a_N\in\R^d$, with repetitions allowed. Suppose the sixth-power sum is constant on a sphere of positive radius and at least one point differs from its center. At least $2d$ points, counted with multiplicity, differ from the center. If $N=2d$, the points are the vertices of a regular cross-polytope with the same center as the given sphere. Conversely, these vertices give a constant sixth-power sum on every concentric sphere.
\end{theorem}

\begin{proof}
Normalize the testing sphere as in Section~\ref{sec:harmonic}. Apply Proposition~\ref{prop:paired} and Corollary~\ref{cor:paired} using Proposition~\ref{prop:cross-positive}. This gives the count and the common positive radius at equality. The angular zeros show that two distinct directions are antipodal or orthogonal. The lines they span are mutually orthogonal, so there are at most $d$ lines and at most two directions on each. Hence $2d$ directions give the antipodal pairs of an orthonormal basis. Conversely, these pairs cancel the odd harmonics and have a scalar quadratic moment, so \eqref{eq:modes} and hence \eqref{eq:components} hold. This also identifies the equality directions as the tight spherical $3$-designs.
\end{proof}

\begin{example}\label{ex:axial}
Let $(e_i)_{i=1}^d$ be an orthonormal basis. Place the same weight $\omega_i$ at each of the points $\pm r_i e_i$, with $r_i>0$. On the unit sphere the weighted sixth-power sum is
\[
 2\sum_{i=1}^d\omega_i\big[(1+r_i^2)^3
              +12(1+r_i^2)r_i^2 x_i^2\big],
 \qquad x_i=\ip{x}{e_i}.
\]
It is constant exactly when the numbers $\omega_i r_i^2(1+r_i^2)$ agree, as follows by evaluation at the coordinate vectors. In particular $\omega_i=c/[r_i^2(1+r_i^2)]$ with $c>0$ gives the constant $2c\sum_i(1+r_i^2)^2/r_i^2+24c$. The weighted fourth-power sum has angular term $8c\sum_i x_i^2/(1+r_i^2)$, which varies if the radii differ.
\end{example}

This example shows why the single-exponent rigidity theorem needs equal weights. For positive weights $w_i$ of total mass $T$, the weighted row sum is $T$, with diagonal $K(1)w_j$. Multiplying by $w_j r_j^{2p}$ gives
\[
 \sum_{i<j} w_iw_j W_p(r_i,r_j,u_{ij})
 =\sum_j w_jr_j^{2p}(T-K(1)w_j).
\]
The individual pair estimates continue to hold, while the right side depends on the individual weights.

\section{Icosahedral rigidity}\label{sec:ico}

\subsection{The angular polynomial}
The regular icosahedron has vertices
\begin{equation}\label{eq:ico-coordinates}
 (0,\pm1,\pm\varphi),\qquad(\pm1,\pm\varphi,0),\qquad
 (\pm\varphi,0,\pm1),\qquad \varphi=(1+\sqrt5)/2.
\end{equation}
Dividing by their common length gives distinct-vertex inner products $-1$ and $\pm1/\sqrt5$, since $\varphi/(1+\varphi^2)=1/\sqrt5$. As for the cross-polytope, use a factor $1+u$ and square the factors at the interior zeros. After normalizing the constant harmonic coefficient, the quintic is
\[
 K(u)=\frac{75}{8}(1+u)\left(u^2-\frac15\right)^2,\qquad K(1)=12 .
\]
Using the degree-$0$ through degree-$5$ polynomials in dimension three gives
\begin{equation}\label{eq:Kico}
 K(u)=1+\frac{15}{7}H_1(u)+\frac{30}{7}H_2(u)
          +\frac{20}{3}H_3(u)+\frac{75}{8}H_4(u)+\frac{75}{8}H_5(u).
\end{equation}
The paired formula \eqref{eq:pair} reduces positivity at unequal positive radii to controlling the correction
\[
 M_5=1+\sum_{\ell=1}^4 b_\ell\frac{B_\ell-1}{A-1}H_\ell(u).
\]
In the cubic argument, an upper bound on one radial coefficient and a lower bound on another retained enough of the nonnegative angular term. Here the signs of the four angular terms depend on $u$. We compare the growth rates of their radial polynomials to keep track of the relative sizes of the four radial factors.

\subsection{Radial estimates}
In dimension three, expanding $(t-u)^5$ as in \eqref{eq:Gexp} gives
\begin{align*}
 G_1(t)&=t^4+\frac65t^2+\frac3{35},&
 G_2(t)&=t^3+\frac37t,\\
 G_3(t)&=t^2+\frac19,&
 G_4(t)&=t,\qquad G_5(t)=1.
\end{align*}
The logarithmic derivative $tG_\ell'(t)/G_\ell(t)$ measures the growth of $\log G_\ell(t)$ with respect to $\log t$. In Section~\ref{sec:cross} we compared growth with that of the leading monomials. To compare the present polynomials with one another, divide the logarithmic derivatives by their respective degrees:
\[
 L_\ell(t)=\frac{tG_\ell'(t)}{(p-\ell)G_\ell(t)},\qquad 1\le\ell<p.
\]
The normalization gives slope one for the leading monomial $t^{p-\ell}$ in every degree.

\begin{lemma}\label{lem:ico-slopes}
For $p=5$ and $d=3$, the slopes satisfy $0<L_1(t)<L_2(t)<L_3(t)<L_4(t)=1$ for $t\ge1$.
\end{lemma}

\begin{proof}
The first three slopes are
\[
 \frac{35t^4+21t^2}{35t^4+42t^2+3},\qquad
 \frac{7t^2+1}{7t^2+3},\qquad
 \frac{9t^2}{9t^2+1}.
\]
The successive differences $L_2-L_1$ and $L_3-L_2$ have numerators $77t^4+3$ and $11t^2-1$ over the products of the respective denominators. Both are positive on $[1,\infty)$. Also $L_1>0$, $L_3<1$ and $L_4=1$.
\end{proof}

Integrating the slopes gives an ordering of the normalized logarithmic ratios between the two radii. The following lemma uses that order to group the signed terms in \eqref{eq:res}.

\begin{lemma}[Ordered slopes]\label{lem:mixture}
Suppose the normalized logarithmic slopes for the radial polynomials satisfy $0\le L_1(t)\le\cdots\le L_{p-1}(t)\le1$ for $t\ge1$. For unequal positive radii, $M_p(r,s,u)$ is a convex combination of the angular tails
\begin{equation}\label{eq:tails}
 F_{m,j}(u)=1+\sum_{\ell=j}^{p-1}b_\ell
            \left(\frac{p-\ell}{p}\right)^{2m}H_\ell(u),
 \qquad m\ge1,\quad 1\le j\le p .
\end{equation}
Here $F_{m,p}=1$. If a lower bound holds for every tail, then it holds for $M_p$. The total coefficient of the tails at each order $m$ is strictly positive.
\end{lemma}

\begin{proof}
Let $h=|\log(r/s)|$ and define
\[
 z_\ell=\frac{|\log G_\ell(\tau(r))-\log G_\ell(\tau(s))|}
                  {(p-\ell)h},\qquad 1\le\ell<p.
\]
Then $hz_\ell$ is the integral of $L_\ell(t)$ against $\mathrm d\log t$ from the smaller to the larger of $\tau(r)$ and $\tau(s)$. The integrals are ordered and bounded by the difference of the endpoint logarithms, which is less than $h$ by Lemma~\ref{lem:tau-ratio}. Set $z_0=0$ and $z_p=1$.

Recall that $\tau(t)=\cosh(\log t)$. The definitions of $A$ and $B_\ell$ give $A=\cosh(ph)$ and $B_\ell=\cosh((p-\ell)hz_\ell)$. Expanding their series in \eqref{eq:res} gives, at order $m$, the expression
\[
 1+\sum_{\ell=1}^{p-1}b_\ell
     \left(\frac{p-\ell}{p}\right)^{2m}H_\ell(u)z_\ell^{2m},
 \qquad
 \text{with weight }\frac{(ph)^{2m}}{(2m)!(\cosh(ph)-1)}.
\]
These weights are positive and sum to one. For $0=z_0\le z_1\le\cdots\le z_p=1$, the elementary identity
\[
 1+\sum_{\ell=1}^{p-1}c_\ell z_\ell
 =\sum_{j=1}^p(z_j-z_{j-1})\left(1+\sum_{\ell=j}^{p-1}c_\ell\right)
\]
follows by telescoping the coefficient of each $c_\ell$. Apply it with $z_\ell^{2m}$ in place of $z_\ell$. The coefficients $z_j^{2m}-z_{j-1}^{2m}$ are nonnegative and sum to one, and the expressions in parentheses become exactly $F_{m,j}(u)$. The hyperbolic cosine series converge absolutely, and for fixed $u$ the tails are bounded independently of $m,j$. This proves the convex combination assertion.
\end{proof}

\subsection{Angular positivity in dimension three}
For fixed dimension and degree, the tails tend uniformly to one as $m$ grows. In dimension three we estimate all orders $m\ge3$ together and check the orders $m=1,2$ separately.

\begin{proposition}\label{prop:ico-positive}
For the angular polynomial \eqref{eq:Kico}, the correction satisfies
$M_5(r,s,u)\ge22/75>0$ for unequal positive radii and $u\in[-1,1]$. Consequently $W_5(r,s,u)\ge0$ for all $r,s\ge0$ and $u\in[-1,1]$, strictly when $r\ne s$.
\end{proposition}

\begin{proof}
By the addition formula and Cauchy--Schwarz, $|H_\ell(u)|\le H_\ell(1)$ for $-1\le u\le1$. In dimension three the products $b_\ell H_\ell(1)$ for $\ell=1,\ldots,4$ are $15/7,20/7,8/3,15/7$. For $m\ge3$ use this bound, with the improvement $H_2(u)\ge-H_2(1)/2$. Bounding the possible negative terms even when a tail omits them gives
\[
 F_{m,j}\ge 1-\frac{15}{7}(4/5)^6-\frac{10}{7}(3/5)^6
                 -\frac83(2/5)^6-\frac{15}{7}(1/5)^6
             =\frac{118306}{328125}>\frac13 .
\]
For $m=2$ and $j\ge2$, apply the absolute bounds to the degrees $\ell=2,3,4$ with weights $((5-\ell)/5)^4$. This gives $F_{2,j}\ge7324/13125>1/3$. For $m=1$ and $j\ge3$, the same estimate using degrees $3,4$ and weights $((5-\ell)/5)^2$ gives $F_{1,j}\ge256/525>1/3$.

It remains to bound $F_{2,1}$, $F_{1,1}$ and $F_{1,2}$. In powers of $v=1+u\ge0$, the first is
\[
 F_{2,1}=\frac{802}{1875}+\frac{622}{4375}v+\frac{211}{1750}v^2
                  +\frac{83}{750}v^3+\frac{3}{200}v^4>\frac13 .
\]
Write $Q=F_{1,1}$, so that
\begin{equation}\label{eq:quartic}
 Q(u)=\frac{29}{56}+\frac{128}{175}u+\frac{171}{140}u^2
                      +\frac{16}{15}u^3+\frac38u^4 .
\end{equation}
Also $F_{1,2}=Q-(48/35)u$. Both quartics are strictly convex, since
\[
 Q''(u)=\frac92\left(u+\frac{32}{45}\right)^2+\frac{527}{3150}.
\]
For $u\le0$, convexity and $F_{1,2}'(0)=-16/25$ imply $F_{1,2}\ge29/56$. For $u\ge0$ discard its nonnegative cubic and quartic terms. Completing the square in $29/56-(16/25)u+(171/140)u^2$ gives the lower bound $519523/1197000>1/3$. Finally $Q(-1)=166/525<1/3$ and $Q'(-1)=-2/175$. Its tangent line there gives $Q(u)\ge166/525-4/175=22/75$ throughout $[-1,1]$.

Every tail is now bounded below by $22/75$. Lemmas~\ref{lem:ico-slopes} and \ref{lem:mixture} give the bound on $M_5$. Apply \eqref{eq:pair} at positive radii and the boundary formulas at zero radii to obtain the claims for $W_5$.
\end{proof}

\begin{theorem}\label{thm:ico}
Let $a_1,\ldots,a_N\in\R^3$, with repetitions allowed. Suppose the tenth-power sum is constant on a sphere of positive radius and at least one point differs from its center. At least twelve points, counted with multiplicity, differ from the center. If $N=12$, the points are the vertices of a regular icosahedron with the same center as the given sphere. Conversely, these vertices give a constant tenth-power sum on every concentric sphere.
\end{theorem}

\begin{proof}
Normalize the testing sphere. Since $K(1)=12$, Propositions~\ref{prop:paired} and \ref{prop:ico-positive} give the count. At equality Corollary~\ref{cor:paired} gives a common positive radius and all off-diagonal inner products lie in $\{-1,\pm1/\sqrt5\}$.

Fix one direction as a pole and write $c_*=1/\sqrt5$. The degree-two case of \eqref{eq:components} gives $\sum_i u_{ij}^2=12/3=4$. If $k$ other directions are antipodal to the pole, then $1+k+(11-k)/5=4$, so $k=1$. The same applies at every direction. Each of the other five antipodal pairs has one point at height $c_*$ and one at height $-c_*$.

Project the five upper points to the equatorial plane and normalize their lengths. The two possible inner products between the projected points are
\[
 \frac{c_*-c_*^2}{1-c_*^2}=\frac{\sqrt5-1}{4}=\cos(2\pi/5),
 \qquad
 \frac{-c_*-c_*^2}{1-c_*^2}=-\frac{\sqrt5+1}{4}=\cos(4\pi/5).
\]
Measuring angles from one projected point, the other four occupy the distinct positions $\pm2\pi/5$ and $\pm4\pi/5$. Thus they form a regular pentagon. The antipodal pentagon and the two poles determine the configuration up to orthogonal transformation. The normalized coordinates \eqref{eq:ico-coordinates} have the required inner products and therefore realize this configuration. Conversely, they give $K(\ip{\xi_i}{\xi_j})=0$ off the diagonal. More generally, for $N=K(1)$ directions with this property, the sum of $K(\ip{\xi_i}{\xi_j})$ over all ordered pairs is $N^2$. The constant term already accounts for $N^2$. By the addition formula, each remaining term in the harmonic expansion of the sum is a positive multiple of $\sum_m(\sum_iY_{\ell m}(\xi_i))^2$, since $b_\ell>0$ for this $K$. Thus all harmonic sums vanish, and \eqref{eq:modes} gives constancy at any common positive radius.
\end{proof}

\section{Tight spherical 5-designs}\label{sec:general}

\subsection{The general angular polynomial and radial estimates}
The distinct-vertex inner products of a tight spherical $5$-design in dimension $d$ are $-1$ and $\pm1/\sqrt{d+2}$ \cite[Theorem~5.12 and Example~8.3]{DGS}. Using the quintic construction from Section~\ref{sec:ico} and normalizing the constant harmonic coefficient gives
\begin{equation}\label{eq:K5}
 K(u)=\frac{d(d+2)^2}{2(d+1)}(1+u)\left(u^2-\frac1{d+2}\right)^2,
 \qquad K(1)=d(d+1).
\end{equation}
In the monic harmonic basis, the coefficients of positive degree are
\[
 (b_1,b_2,b_3,b_4,b_5)
 =\left(\frac{5d}{d+4},\frac{2d(d+2)}{d+4},\frac{4d(d+2)}{d+6},
            \frac{d(d+2)^2}{2(d+1)},\frac{d(d+2)^2}{2(d+1)}\right).
\]
All five are positive. Expanding $(v-u)^5$ as in \eqref{eq:Gexp} gives
\begin{equation}\label{eq:Gs}
\begin{aligned}
 G_1(v)&=v^4+\frac{6v^2}{d+2}+\frac3{(d+2)(d+4)},&
 G_2(v)&=v^3+\frac{3v}{d+4},\\
 G_3(v)&=v^2+\frac1{d+6},&
 G_4(v)&=v,\qquad G_5(v)=1.
\end{aligned}
\end{equation}
The first three normalized logarithmic slopes are
\[
 \frac{(d+2)(d+4)v^4+3(d+4)v^2}{(d+2)(d+4)v^4+6(d+4)v^2+3},
 \qquad \frac{(d+4)v^2+1}{(d+4)v^2+3},
 \qquad \frac{(d+6)v^2}{(d+6)v^2+1}.
\]
As in Lemma~\ref{lem:ico-slopes}, the differences $L_2-L_1$ and $L_3-L_2$ have numerators $(d+4)(d+8)v^4+3$ and $(d+8)v^2-1$ over the products of the respective denominators. Both are positive for $v\ge1$. Hence $0<L_1<L_2<L_3<L_4=1$ and Lemma~\ref{lem:mixture} applies for every $d\ge2$.

\subsection{A constraint on the angular combination}
The slope ordering gives the convex combination in Lemma~\ref{lem:mixture}, but some of its tails can be negative. For example, \eqref{eq:tails} gives $F_{1,3}(-1)=-272/715$ for $d=7$ and $-15592/19575$ for $d=23$. To control its weight, we use a further comparison between two slopes. The formula for $L_2$ gives
\[
 L_2(v)\ge L_2(1)=\frac{d+5}{d+7}=:\gamma,\qquad v\ge1.
\]
Since $L_4=1$, integration between the two folded radii as in Lemma~\ref{lem:mixture} gives $z_2\ge\gamma z_4$. This bound keeps information about the relative sizes of the logarithmic ratios when we pass to the angular problem.

Fix an order $m\ge1$ and write $y_\ell=z_\ell^{2m}$ for $1\le\ell\le4$. The expression at that order in the proof of Lemma~\ref{lem:mixture} is
\begin{equation}\label{eq:order}
 S_m=1+\sum_{\ell=1}^4 b_\ell
      \left(\frac{5-\ell}{5}\right)^{2m}H_\ell(u)y_\ell.
\end{equation}
We have $0\le y_1\le y_2\le y_3\le y_4\le1$ and $y_2\ge\gamma^{2m}y_4\ge\gamma^{2m}y_3$. In the telescoping formula for $S_m$, the weights of $F_{m,5}=1$ and $F_{m,4}$ are $1-y_4$ and $y_4-y_3$. The remaining weights sum to $y_3$. If $y_3>0$, we also have $y_2>0$, and the remaining combination, divided by $y_3$, is
\[
 \frac{y_2}{y_3}
 \left(\frac{y_1}{y_2}F_{m,1}
       +\left(1-\frac{y_1}{y_2}\right)F_{m,2}\right)
       +\left(1-\frac{y_2}{y_3}\right)F_{m,3}.
\]
Here $y_1/y_2\in[0,1]$ and $y_2/y_3\in[\gamma^{2m},1]$. The expression is affine in each ratio separately. Interpolating first in one and then in the other writes it as a convex combination of the four polynomials
\begin{equation}\label{eq:corners}
\begin{gathered}
 F_{m,1},\qquad F_{m,2},\\
 \gamma^{2m}F_{m,1}+(1-\gamma^{2m})F_{m,3},\qquad
 \gamma^{2m}F_{m,2}+(1-\gamma^{2m})F_{m,3}.
\end{gathered}
\end{equation}
When $y_3=0$, only $F_{m,4}$ and $F_{m,5}$ contribute. Thus the possibly negative tail $F_{m,3}$ appears only with a compensating contribution from $F_{m,1}$ or $F_{m,2}$.

\subsection{Uniform positivity}
For $m\ge3$, Appendix~\ref{app:cert} bounds $S_m$ directly by a quadratic estimate and obtains $S_m>1/3$. For $m=1,2$ the four polynomials in \eqref{eq:corners} have degree at most four in $u$. The same appendix proves that they are at least $7/25$ on $[-1,1]$ in every integer dimension $d\ge2$, using an exact univariate certificate. For the other two tails, $F_{m,5}=1$ and
\[
 b_4 H_4(u)\ge -\frac{9b_4}{(d+4)^2}\ge-\frac92
\]
by completing the square in $u^2$ in $H_4$. Hence $F_{m,4}\ge1-9/(2\cdot25^m)>1/3$. It follows that $S_m\ge7/25$ for every order. The series weights in Lemma~\ref{lem:mixture} sum to one and the weight at $m=3$ is positive for unequal positive radii. Therefore
\begin{equation}\label{eq:uniformbound}
 M_5(r,s,u)>\frac7{25}
 \qquad(r,s>0,\ r\ne s,\ -1\le u\le1).
\end{equation}
This includes unequal reciprocal radii, for which $M_5=1$.

\begin{theorem}\label{thm:general}
Let $d\ge2$ and let $a_1,\ldots,a_N\in\R^d$, with repetitions allowed. Suppose the tenth-power sum is constant on a sphere of positive radius and at least one point differs from its center. At least $d(d+1)$ points, counted with multiplicity, differ from the center. When $N=d(d+1)$, constancy holds precisely for tight spherical $5$-designs on spheres of positive radius concentric with the given sphere. Equivalently, the points lie on such a concentric sphere and their directions are the two unit vectors on each of $d(d+1)/2$ equiangular lines with common absolute inner product $1/\sqrt{d+2}$.
\end{theorem}

\begin{proof}
Normalize the testing sphere.
The bound \eqref{eq:uniformbound}, the paired formula \eqref{eq:pair} and the formulas at zero radii give nonnegative contributions for $K$ in \eqref{eq:K5}, with strict positivity whenever the radii differ. Proposition~\ref{prop:paired} gives the count, and Corollary~\ref{cor:paired} forces a common positive radius at equality. Then \eqref{eq:modes} gives the design property. Conversely, the design property gives \eqref{eq:modes} at any positive common radius.

For the description by lines, put $N=d(d+1)$. Fix a direction and let $n_-$ count its antipodes. The angular zeros are $-1$ and $\pm1/\sqrt{d+2}$, and the degree-two case of \eqref{eq:components} gives
\[
 1+n_-+\frac{N-1-n_-}{d+2}=\frac Nd .
\]
It follows that $n_-=1$. Hence the lines have the stated cardinality and angle. Conversely, such a collection of lines yields $N$ distinct unit vectors by taking both orientations, and $K$ vanishes on the inner products of distinct vectors. The addition-formula argument in the proof of Theorem~\ref{thm:ico} gives the design property. This is Gerzon's absolute bound for equiangular lines \cite[Theorem~3.5]{LS}. The rank-one orthogonal projections onto the lines have Gram matrix under the trace inner product with diagonal $1$ and constant off-diagonal $1/(d+2)<1$. The matrix is positive definite, so the projections are linearly independent in the space of symmetric matrices of dimension $d(d+1)/2$.
\end{proof}

Here tightness means attaining the classical spherical Fisher bound \cite[Theorem~5.12 and Definition~5.13]{DGS}. The known tight $5$-designs occur in dimensions $2,3,7,23$, with $6,12,56,552$ points, respectively \cite[Examples~5.14 and 8.3]{DGS}. The designs in dimensions $7$ and $23$ are unique up to orthogonal transformation. These uniqueness results follow from Bannai--Sloane and from the uniqueness of the regular two-graph on 276 vertices, respectively \cite{BS,GS,CK}. In dimension $d>3$, a necessary condition is $d=(2m+1)^2-2$ for an integer $m\ge1$ \cite{BDI,BDII,BMV}. Nonexistence is known for $d=47,79$ and infinitely many further dimensions in this family \cite{BMV,NV,Xu}. The existence problem remains unresolved in other admissible dimensions. Where nonexistence is known, the cardinality bound in Theorem~\ref{thm:general} is strict.

Theorem~\ref{thm:general} includes the planar hexagon for six points counted with multiplicity. For distinct points this case also follows from the planar results \cite{ShmaloCircle,Planar}. The proof for the icosahedron in Section~\ref{sec:ico} is analytic. The uniform proof applies in all dimensions and gives the sharp bound for the radial correction in Appendix~\ref{app:sharp}.

\subsection{Higher harmonic degrees}
Since $G_p=1$ and $B_p=1$, the radial correction \eqref{eq:res} has degree at most $p-1$ in $u$, independently of $d$. For fixed $p$, the paired positivity problem has two radial parameters and one angular variable. The uniform tenth-power estimate suggests that harmonic degree may help account for the difficulty of these inequalities. In the planar problem \cite{Planar}, for example, the dimension is fixed while the harmonic degree grows with the number of vertices.

The normalized $E_8$ roots form a tight spherical $7$-design of $240$ points in $\R^8$ \cite[Example~8.4]{DGS}. The inner products between distinct roots after normalization are $-1,-1/2,0,1/2$. These are the zeros of the angular polynomial
\[
 K(u)=\frac{640}{3}(1+u)u^2\left(u^2-\frac14\right)^2.
\]
Its constant harmonic coefficient is one and $K(1)=240$. The design property gives constancy of the fourteenth-power sum on every concentric sphere. Bannai and Sloane \cite{BS} proved that the tight spherical $7$-design in $\R^8$ is unique up to orthogonal transformation. This suggests the following inverse statement for unrestricted radii.

\begin{conjecture}[$E_8$ rigidity]\label{conj:e8}
Let $a_1,\ldots,a_{240}\in\R^8$, with repetitions allowed. Suppose the fourteenth-power distance sum is constant on a sphere of positive radius with center $c$, and at least one $a_i$ differs from $c$. Then the points are the images of the $240$ distinct roots of $E_8$ under $v\mapsto c+\lambda Qv$ for some $\lambda>0$ and orthogonal transformation $Q$.
\end{conjecture}

For this polynomial, the angular tails in \eqref{eq:tails} satisfy
\[
 F_{1,3}(-1)=-\frac{253}{147},\qquad F_{1,5}(-1)=-\frac{328}{147}.
\]
Taking the minimum over all tails therefore gives a negative lower bound, even if the normalized slopes are ordered for $p=7$. In the tenth-power problem, a further relation between the radial ratios limits the weight of the negative tail and restores positivity. The sign of the actual paired contribution for $p=7$ remains a separate question.

More generally, for $m\ge1$ define
\[
 D(d,2m)=\binom{d+m-1}{m}+\binom{d+m-2}{m-1},
 \qquad
 D(d,2m+1)=2\binom{d+m-1}{m}.
\]
The classical spherical Fisher bound gives at least $D(d,p)$ points in a spherical $p$-design on the unit sphere in $\R^d$, with equality defining a tight design \cite[Theorems~5.11 and 5.12 and Definition~5.13]{DGS}. We conjecture the same lower bound for constant distance potentials when the points have unrestricted radii.

\begin{conjecture}\label{conj:fisher}
Let $d,p\ge2$ be integers and let $a_1,\ldots,a_N\in\R^d$, with repetitions allowed. Suppose the $(2p)$th-power distance sum is constant on a sphere of positive radius and at least one $a_i$ differs from its center. Then at least $D(d,p)$ points, counted with multiplicity, differ from the center. If $N=D(d,p)$, the points lie on a concentric sphere of positive radius and their directions form a tight spherical $p$-design.
\end{conjecture}

Theorems~\ref{thm:cross} and \ref{thm:general} prove Conjecture~\ref{conj:fisher} for $p=3$ and $p=5$, respectively. Since $D(8,7)=240$, its equality case in dimension eight gives Conjecture~\ref{conj:e8} by the uniqueness result of Bannai and Sloane. In dimension two, $D(2,p)=p+1$ and the tight designs are regular $(p+1)$-gons \cite[Example~5.14]{DGS}. With $N=p+1$ and distinct points, the equality statement is the planar Nikolov--Rafailov conjecture \cite{Planar}.

\appendix
\section{Exact verification of the angular inequalities}\label{app:cert}

\subsection{Orders at least three}
Use $y_\ell$ and $S_m$ from \eqref{eq:order}. The constant term of $b_2H_2$ is $-2(d+2)/(d+4)$, and $b_4H_4\ge-9/2$ as in Section~\ref{sec:general}. Their contributions give a constant lower bound
\[
 C_m=1-2(3/5)^{2m}-\frac{9}{2\cdot25^m}.
\]
To estimate the remaining terms, put
\[
\begin{aligned}
 \lambda_m&=\frac{5d}{d+4}(4/5)^{2m},\\
 Q_m&=\frac{2d(d+2)}{d+4}(3/5)^{2m}
       \left[1-\frac{2(d+4)}{d+6}
                    \left(\frac{2}{3\gamma}\right)^{2m}\right].
\end{aligned}
\]
The linear terms in $u$ from $b_1H_1$ and $b_3H_3$ have opposite signs. The first has coefficient $\lambda_m y_1\le\lambda_m y_2$. The magnitude of the second coefficient is at most $\lambda_m y_2$, since $y_3\le y_2/\gamma^{2m}$ and
\[
 \frac{12(d+4)}{5(d+6)}
       \left(\frac{1}{2\gamma}\right)^{2m}\le1
 \qquad(m\ge3,\ \gamma\ge7/9).
\]
Thus their sum is at least $-\lambda_m y_2|u|$. In the cubic term use $u^3\ge-u^2$ and $y_3\le y_2/\gamma^{2m}$. Combining this with the positive quadratic term of $b_2H_2$ gives
\begin{equation}\label{eq:highorders}
 S_m\ge C_m+y_2(Q_m u^2-\lambda_m|u|).
\end{equation}
The bracket in $Q_m$ is positive, since $2(6/7)^6<1$.

For $m\ge5$, dropping the quadratic term gives
\[
 C_m-\lambda_m\ge 1-2(3/5)^{10}-\frac{9}{2\cdot25^5}
                       -5(4/5)^{10}>\frac13 .
\]
At $m=3,4$ the full-line lower bound $C_m-\lambda_m^2/(4Q_m)$ increases with $d\ge7$. Indeed, $Q_m/\lambda_m^2$ is a positive multiple, depending only on $m$, of
\[
 \frac{(d+2)(d+4)}{d}
 \left[1-2(2/3)^{2m}\frac{d+4}{d+6}
                    \left(\frac{d+7}{d+5}\right)^{2m}\right].
\]
The first factor increases for $d\ge7$. The bracket increases because the logarithmic derivative of the term subtracted from one is
\[
 \frac{2}{(d+4)(d+6)}-\frac{4m}{(d+5)(d+7)}<0.
\]
At $d=7$ the lower bound is greater than $3/8$ at both orders. For the remaining integer dimensions $2\le d\le6$, set $v_*=\min(1,\lambda_m/(2Q_m))$. The entries below are lower bounds for $1000(C_m+Q_mv_*^2-\lambda_m v_*)$, rounded down.
\begin{center}
\begin{tabular}{c@{\qquad}rrrrr}
\toprule
$d$ & 2 & 3 & 4 & 5 & 6\\
\midrule
$m=3$ & 519 & 440 & 399 & 385 & 389\\
$m=4$ & 711 & 652 & 616 & 595 & 584\\
\bottomrule
\end{tabular}
\end{center}
The minimum of $Q_m v^2-\lambda_m v$ on $0\le v\le1$ is nonpositive, so multiplication by $0\le y_2\le1$ preserves this lower bound. This proves $S_m>1/3$ for all $m\ge3$.

\subsection{Orders one and two}
For $m=1,2$, use each of the four polynomials in \eqref{eq:corners} in turn. Subtract $7/25$, then multiply by the positive factor $2(d+1)(d+4)(d+6)5^{2m}$. For the two convex mixtures with $F_{m,3}$, also multiply by $(d+7)^{2m}$ to clear the denominator of $\gamma^{2m}$. By \eqref{eq:tails} and the formulas in Section~\ref{sec:general}, each resulting polynomial $P(d,u)$ is of degree at most four in $u$. Its degree in $d$ is at most $D=5$ for the first two polynomials and $D=5+2m$ for the mixtures.

For each such polynomial we use forward differences in dimension, $\Delta P(d,u)=P(d+1,u)-P(d,u)$. Take starting dimension $d_0=2$, except for $F_{1,2}$, for which we take $d_0=3$ and check $d=2$ separately. For an integer $d\ge d_0$, Newton's formula gives
\[
 P(d,u)=\sum_{j=0}^D\binom{d-d_0}{j}\Delta^jP(d_0,u).
\]
This follows by raising the shift operator $1+\Delta$ to the power $d-d_0$ and using $\Delta^{D+1}P=0$. The binomial coefficients are nonnegative for integer $d\ge d_0$. Thus it suffices to verify nonnegativity of the $D+1$ univariate polynomials $\Delta^jP(d_0,u)$ on $[-1,1]$, together with the separate planar case. This reduction is for integer dimensions.

For each univariate polynomial $R$, begin on the interval $[-1,1]$. On a trial subinterval $[a,b]$ write $R(a+(b-a)x)=\sum_{i=0}^4 p_i x^i$. Its coefficients in the degree-four Bernstein basis $\binom4k x^k(1-x)^{4-k}$ are
\begin{equation}\label{eq:bern}
 \sum_{i=0}^k p_i\frac{\binom ki}{\binom4i},
 \qquad 0\le k\le4 .
\end{equation}
This follows by multiplying $x^i$ by $(x+(1-x))^{4-i}$. The basis functions are nonnegative on $[0,1]$, so the interval is accepted if all five coefficients are nonnegative. Otherwise the checker bisects the interval and applies the same test to both halves, with failure if an interval at depth $12$ is still unaccepted. Accepted closed subintervals cover $[-1,1]$ for every polynomial.

The standard-library Python script \texttt{check\_reduced\_quartics.py} verifies all $61$ univariate quartics, including the separate planar case. It accepts $131$ subintervals with $655$ terminal Bernstein coefficients, using exact rational arithmetic. The count includes only accepted intervals. A separate checker verifies the angular inequalities by exact root counting. These checks supply the inequalities at orders one and two used in Section~\ref{sec:general}.

\section{Sharp paired-kernel bounds}\label{app:sharp}

We first record a limit for the angular tails. In the setting of Lemma~\ref{lem:mixture}, take $s_n=e^n$ and $r_n=e^{n+1/n}$. Each $G_\ell$ has degree $p-\ell$ and positive leading coefficient, so $L_\ell(v)\to1$ as $v\to\infty$. The derivative of $\log\tau(e^y)$ with respect to $y$ is $\tanh y\to1$. By the integral formula in Lemma~\ref{lem:mixture}, the normalized logarithmic ratios $z_\ell$ tend to one for $1\le\ell<p$. Also $|\log(r_n/s_n)|=1/n$, so the series weight at order $m=1$ tends to one. At that order the coefficient $z_1^2-z_0^2$ of $F_{1,1}$ tends to one, and the tails are bounded uniformly in $m,j$ for fixed $d,p,u$. Hence
\begin{equation}\label{eq:limit}
 M_p(r_n,s_n,u)\longrightarrow F_{1,1}(u).
\end{equation}

With the angular polynomials normalized as in \eqref{eq:K3} and \eqref{eq:K5}, define
\[
 \mu_p=\inf\{M_p(r,s,u):\,d\ge2\text{ integer},\
 r,s>0,\ r\ne s,\ -1\le u\le1\}.
\]
For $p=5$, the lower bound $\mu_5\ge7/25$ follows from Section~\ref{sec:general}, and equality follows by taking $d=2$ and $u=-1$ in \eqref{eq:limit}, since $F_{1,1}(-1)=7/25$. The sixth-power infimum is $\mu_3=19/45$, as shown below. By \eqref{eq:pair} and $2(rs)^p(A-1)=(r^p-s^p)^2$, these constants give
\[
 W_p(r,s,u)\ge2(rs)^pK(u)+\mu_p(r^p-s^p)^2 .
\]
The same inequality holds at zero and equal radii by the formulas in Section~\ref{sec:harmonic}. Strict inequality for unequal radii means that neither infimum is attained at finite unequal positive radii.

\subsection{The sixth-power infimum}
For $p=3$ the ordered slopes in Lemma~\ref{lem:mixture} are $v^2/(v^2+1/(d+2))$ and $1$ for $v\ge1$. We have $F_{m,3}=1$, $F_{m,2}\ge1-9^{-m}$, and
\[
 F_{m,1}(u)=1-9^{-m}+d9^{-m}u^2+\frac{3d}{d+2}(4/9)^m u .
\]
At $m=1$ the vertex is $-6/(d+2)$. For $d=2,3$ the minimum on $[-1,1]$ is at $u=-1$ and equals $4/9,19/45$, respectively. For $d\ge4$ the minimum is $8/9-4d/(d+2)^2\ge4/9$, since $(d+2)^2\ge9d$. At $m=2$ and $d\le10$, bounding the linear term below by its value at $u=-1$ gives $F_{2,1}\ge40/81$. For $d\ge10$, completing the square gives $F_{2,1}\ge80/81-64d/[9(d+2)^2]\ge40/81$. For $m\ge3$, the bound $1-1/729-3(4/9)^3>19/45$ suffices. Therefore $M_3>19/45$ for unequal positive radii, because order two carries positive weight. In \eqref{eq:limit}, take $d=3$ and $u=-1$ to approach $19/45$.

\subsection{The dimension-three tenth-power infimum}
In dimension three let $\alpha=\min_{[-1,1]}Q(u)$ for the quartic \eqref{eq:quartic}. In the proof of Proposition~\ref{prop:ico-positive}, every tail except $F_{1,1}=Q$ exceeds $1/3$, and $Q(-1)<1/3$. Since order two carries positive weight, Lemma~\ref{lem:mixture} gives $M_5(r,s,u)>\alpha$ at unequal positive radii. The bound is optimal by \eqref{eq:limit} at the minimizer $u_*$ of $Q$. Simultaneous inversion of the radii gives the same limit with both radii tending to zero, since all the ratios in \eqref{eq:res} enter through the inversion-invariant function $\tau$.

Strict convexity, $Q'(-1)=-2/175$ and $Q'(0)=128/175$ show that $u_*$ is the unique root of $Q'$ in $(-1,0)$. Rational evaluation at $u_-=-0.977797080$ and $u_+=-0.977797079$ gives $Q'(u_-)<0<Q'(u_+)$. The tangent at $u_-$ gives $\alpha\ge Q(u_-)+(u_+-u_-)Q'(u_-)$, and evaluation at $u_-$ gives $\alpha\le Q(u_-)$. These bounds give
\[
 0.316065882723<\alpha<0.316065882724 .
\]
The lower bound $\alpha\ge22/75$ was established in Proposition~\ref{prop:ico-positive}.

\section*{Acknowledgements}
The author is supported by the Centre of Excellence in Mathematics, the Commission on Higher Education, Thailand.

\section*{Generative AI disclosure}
The author initiated and directed the research. ChatGPT (OpenAI), including Astra, contributed to the sixth-power proof and weighted example, the analytic icosahedral proof and ordered-slope decomposition, and the uniform tenth-power extension, including the reduced angular proof and its exact checker. Claude (Anthropic) independently audited the mathematics and computations, including the reduced proof, and reviewed the literature. ChatGPT also assisted with proof integration, certificate replay, the angular calculations for $E_8$ and manuscript preparation. The author is responsible for final verification and presentation.

\end{document}